\documentclass[12pt]{amsart}
\usepackage[utf8]{inputenc}
\usepackage[english]{babel}
\usepackage{cite}
\usepackage{amsthm,amsmath,amssymb,hyperref,amsfonts,tikz,adjustbox}
\usepackage{mathrsfs}
\usetikzlibrary{cd}
\numberwithin{equation}{section}
\usepackage[shortlabels]{enumitem}
\usepackage[a4paper, total={6.8in, 8in}]{geometry}
\usepackage{imakeidx}

\usepackage{enumitem}

\usepackage[noabbrev,capitalize,nameinlink]{cleveref}

\usepackage{tikz}
\usetikzlibrary{cd}
\usetikzlibrary{calc} % `calc` is necessary to draw curved arrows.
\usetikzlibrary{decorations.pathmorphing} % `pathmorphing` is necessary to draw squiggly arrows.

\tikzset{curve/.style={settings={#1},to path={(\tikztostart)
    .. controls ($(\tikztostart)!\pv{pos}!(\tikztotarget)!\pv{height}!270:(\tikztotarget)$)
    and ($(\tikztostart)!1-\pv{pos}!(\tikztotarget)!\pv{height}!270:(\tikztotarget)$)
    .. (\tikztotarget)\tikztonodes}},
    settings/.code={\tikzset{quiver/.cd,#1}
        \def\pv##1{\pgfkeysvalueof{/tikz/quiver/##1}}},
    quiver/.cd,pos/.initial=0.35,height/.initial=0}

\tikzset{tail reversed/.code={\pgfsetarrowsstart{tikzcd to}}}
\tikzset{2tail/.code={\pgfsetarrowsstart{Implies[reversed]}}}
\tikzset{2tail reversed/.code={\pgfsetarrowsstart{Implies}}}
\tikzset{no body/.style={/tikz/dash pattern=on 0 off 1mm}}

\newtheorem{thrm}{Theorem}[section]
\newtheorem{cor}[thrm]{Corollary}

\newtheorem{prop}[thrm]{Proposition}

\theoremstyle{definition}
\newtheorem{defn}[thrm]{Definition}

\newtheorem{rem}[thrm]{Remark}

\crefname{thrm}{The\-o\-rem}{The\-o\-rems}
\crefname{lem}{Lem\-ma}{Lem\-mas}
\crefname{cor}{Corol\-lary}{Corol\-lar\-ies}
\crefname{prop}{Propo\-si\-tion}{Propo\-si\-tions}
\crefname{defn}{De\-f\-i\-n\-i\-tion}{De\-f\-i\-n\-i\-tions}
\crefname{exm}{Ex\-am\-ple}{Ex\-am\-ples}
\crefname{rem}{Re\-mark}{Re\-marks}
\crefname{section}{Sec\-tion}{Sec\-tions}
\crefname{equation}{\unskip}{\unskip}
\crefname{subsection}{Subsection}{Subsections}

\newcommand{\cG}[1]%
{%
	\mathcal G{(#1)}%
}

\begin{document}

% \title[short text for running head]{full title}
\title[F-inverse semigroupoids]{F-inverse semigroupoids}

% \author[short version for running head]{name for top of paper}
\author{Mikhailo Dokuchaev}
\author{Mayumi Makuta}
\address{Instituto de
Matem\'atica, Estat\'\i stica e Ciência da Computação\\
Universidade de S\~ao Paulo\\
05508-090 S\~ao Paulo, SP, Brasil}
\curraddr{}
\email{dokucha@gmail.com, may.makuta@gmail.com}

%\thanks{Thanks}
\keywords{Partial action, groupoid, $F$-inverse semigroupoid}

\begin{abstract}
    We prove that the category of $F$-inverse semigroupoids, with those morphisms which send  the greatest element of any $\sigma$-class to the greatest element of a $\sigma$-class, is equivalent to an appropriate  category of unital partial actions of groupoids on unital idempotent inverse semigroupoids. 
\end{abstract}

\maketitle

\section{Introduction}  

 An  interesting class of inverse semigroups closely related to groups is formed by the  $F$-inverse semigroups.  An inverse semigroup $S$ is called $F$-inverse if each $\sigma$-class of $S$ has a greatest element, where $\sigma$ is the minimum group congruence on $S$. Besides the groups, the class of $F$-inverse semigroups contains all free inverse semigroups \cite[Proposition 7.5.6]{LawsonBook}. It is well-known that the category of $F$-inverse semigroups, with those morphisms which preserve the greatest elements of $\sigma$-classes, is equivalent to the category of the so-called $F$-pairs \cite[Theorem VII.6.9]{Petrich}. It was pointed out in \cite{DokuchaevJohariVilca} that  that an $F$-pair can be identified with  a unital partial action of a group on a meet semilattice and a morphism of $F$-pairs is a unital morphism of unital partial actions. Consequently, the category of $F$-inverse semigroups, with  morphisms that preserve the greatest elements of $\sigma$-classes, is equivalent to the category of unital partial actions of groups on meet semilattices and unital morphisms. 
 
 Our aim is to extend the above mentioned category equivalence result to the multi-object context, replacing groups by groupoids, $F$-inverse semigroups by $F$-inverse semigroupoids and meet semilattices by   idempotent inverse semigroupoids.  Partial actions of ordered groupoids on sets were introduced in \cite{Gilbert} as a generalization of Exel's notion of a partial action of a group \cite{E1}, with further developments of the notion in 
 \cite{BFP}, \cite{BP},  \cite{Marin-Pinedo-Rodriguez_2025_Partial_Groupoid}, \cite{NysOinPin}. 
 On the other hand, as a useful generalization of inverse semigroups, inverse semigroupoids were introduced in \cite{Tilson} and, more generally, in \cite{ExelSemigpdsCstaralgs}, and their partial actions were studied  in \cite{Cordeiro}, \cite{DemeneghiTasca}, \cite{tdmv2025ptheoinvsemigpd} and \cite{PetasnyTamusiunas2026}. In particular,   a multi-object generalization of McAlister's  $P$-theorem was established in \cite{tdmv2025ptheoinvsemigpd}.

  In Section~\ref{sec:Preliminaries} we recall several notions and introduce the category $\mathcal F$  of $F$-inverse semigroupoids. Section~\ref{sec:PartialActions} deals with unital partial actions of groupoids on idempotent inverse semigroupoids. Given such a partial action  we prove that the corresponding semidirect product  is an $F$-inverse semigroupoid (see Proposition~\ref{prop:F-inverseSemidirect}). In Section~\ref{sec:FunctorsFK} we construct the functors $K : \mathcal{F} \to \mathcal{I}$ and
 $F: \mathcal{I} \to \mathcal{F},$ where $\mathcal{I}$ is an appropriate category of unital partial actions of groupoids on unital idempotent inverse semigroupoids. Finally in Section~\ref{sec:EquivalenceCategories} we prove    that $K$ and $F$ establish an equivalence between the categories (see Theorem~\ref{teo:Equivalence}).

\section{Preliminaries}\label{sec:Preliminaries}

Recall that a \emph{semicategory} $\mathcal{C}$ consists of:
\begin{enumerate}[label=(\arabic*)]
    \item a class $\operatorname{Ob}(\mathcal{C})$ of objects;
    
    \item for every pair of objects $A,B \in \operatorname{Ob}(\mathcal{C})$,
    a set
    \[
        \operatorname{Hom}_{\mathcal{C}}(A,B),
    \]
    whose elements are called \emph{morphisms} from $A$ to $B$;
    
    \item for every triple of objects $A,B,C$,
    a composition function
    \[
        \operatorname{Hom}_{\mathcal{C}}(B,C)
        \times
        \operatorname{Hom}_{\mathcal{C}}(A,B)
        \longrightarrow
        \operatorname{Hom}_{\mathcal{C}}(A,C),
    \]
    written
    \[
        (g,f) \longmapsto g \circ f.
    \]
\end{enumerate}

The composition is required to satisfy the associativity axiom: for every
sequence of morphisms
\[
A \xrightarrow{f} B \xrightarrow{g} C \xrightarrow{h} D,
\]
we have
\[
    h \circ (g \circ f) = (h \circ g) \circ f.
\]

% No identity morphisms are required.

% A \emph{category} is a semicategory $\mathcal{C}$ equipped, for every
% object $A$, with an identity morphism
% \[
% 1_A \in \operatorname{Hom}_{\mathcal{C}}(A,A)
% \]
% such that, for every morphism $f\colon A \to B$,
% \[
% 1_B \circ f = f = f \circ 1_A.
% \]

Thus, a semicategory satisfies all axioms for a category, except the existence of an identity morphism for every object. Given a morphism $f: A \to B$, $A$ will be called the \emph{source} of $f$ and denoted by $\mathbf{s}(f)$, and $B$ will be called the \emph{target} of $f$ and denoted by $\mathbf{t}(f)$.

Given a semicategory $\mathcal{C}$, a \emph{subsemicategory} $\mathcal{D}$ consists of:

\begin{enumerate}[label=(\arabic*)]
    \item a collection of objects of $\mathcal{C}$;
    \item for each pair $A,B$ of objects in $\mathcal{D}$, a subset
    \[
        \mathcal{D}(A,B)\subseteq\mathcal{C}(A,B);
    \]
    \item these chosen morphisms are \emph{closed under composition}:
\end{enumerate}

so if
\[
f:A\to B,\qquad g:B\to C
\]
are both in $\mathcal{D}$, then
\[
g\circ f:A\to C
\]
must also be in $\mathcal{D}$.

    A \emph{semigroupoid} is a small semicategory. Given a semigroupoid $\mathcal{S}$, we shall use the same symbol $\mathcal{S}$ to denote the set of all its morphisms and $s \in \mathcal{S}$ means that $s$ is a morphism. Thus, by an element of $\mathcal{S}$ we mean a morphism of the semicategory $\mathcal{S}$. When we work with objects, it will be stated explicitly. Given elements $s,t$ we write $\exists st$ if the target of $t$ equals the source of $s$. By a \emph{homomorphism} of semigroupoids we mean a functor of semicategories. A \emph{subsemigroupoid} of a semigroupoid $\mathcal{S}$ is a subsemicategory of $\mathcal{S}$. We say that a semigroupoid is \emph{unital} if it is a category.

For a semigroupoid $\mathcal{S}$, if for all $s \in \mathcal{S}$ there exists a unique element $s^{-1}\in \mathcal{S}$ such that $\exists ss^{-1}$, $\exists s^{-1}s$ and the following equalities hold: \[ss^{-1}s = s; \quad s^{-1}ss^{-1} = s^{-1}, \] then $\mathcal{S}$ is called an \emph{inverse semigroupoid}. An \emph{inverse subsemigroupoid} of $\mathcal{S}$ is a subsemigroupoid closed under the inversion map of $\mathcal{S}$. An element $e \in \mathcal{S}$ is an \emph{idempotent} if $\exists ee$ and $ee = e^2 = e$. In this case, $e = e^{-1}$. Denote by $E(\mathcal{S})$ the set of idempotents of $\mathcal{S}$. It will be convenient for us to use $\epsilon$ to represent an object of $\mathcal{S}$. If the object $\epsilon$ of $\mathcal{S}$ has identity morphism, then we denote it by the same symbol $\epsilon$. The set of all objects of the inverse semigroupoid $\mathcal{S}$ will be denoted by $\mathcal{S}^{(0)}$.
% A \emph{small inverse category} is an inverse semigroupoid every object of which has an identity morphism. Since all inverse categories in this paper will be small, we shall omit the adjective small when referring to a small inverse category. %Given an inverse category $\mathcal{S}$, denote by $\mathcal{S}^{(0)}$ the set of all its identity morphisms.
By an \emph{idempotent inverse semigroupoid} we mean an inverse semigroupoid in which every element is an idempotent. Thus, the only morphisms of an idempotent inverse category are the endomorphisms of the objects, and for every object, the semigroup of its endomorphisms is a meet semilattice. We say that a meet semilattice is \emph{unital} if it has a greatest element. Therefore, we can see a unital idempotent inverse semigroupoid $\Lambda$ as a disjoint union of unital meet semilattices \[\Lambda = \bigsqcup_{\epsilon \in \Lambda^{(0)}}\Lambda_\epsilon.\]

In all what follows $\mathcal{G}$ will denote a groupoid and $\Lambda$ will stand for a unital idempotent inverse semigroupoid.

An \emph{ideal} $I$ of $\Lambda = \bigsqcup_{\epsilon \in \Lambda^{(0)}}\Lambda_\epsilon$ is a subsemigroupoid such that for all $e \in I$ and $f \in \Lambda$ for which $\exists ef$, we have that $ef,fe \in I$. Thus $I = \bigsqcup_{\epsilon \in I^{(0)}}I_\epsilon$, where $I^{(0)} \subseteq \Lambda^{(0)}$ and $I_\epsilon$ is an ideal of $\Lambda_\epsilon$, for all $\epsilon \in I^{(0)}$. We say that the ideal $I$ is \emph{unital} if each $I_\epsilon$ is a principal order ideal of $\Lambda_\epsilon$, for every $\epsilon \in I^{(0)}$. Note that if I is an ideal of $\Lambda$, then $I$ is a subsemigroupoid of $\Lambda$. Moreover, if $I$ is a unital ideal of $\Lambda$, then it is a subsemigroupoid of $\Lambda$, which is a category with its own identities, so that $I$ is a unital semigroupoid with its own unity elements.

Recall that a groupoid is a small category in which every morphism is an isomorphism. Note that for a groupoid $\mathcal{G}$, the symbol $\mathcal{G}^{(0)}$, besides denoting the objects of $\mathcal{G}$, also represents the set of its identity morphisms. 

On any semigroupoid, define a \emph{partial order} by setting: $s \leqslant t \iff s = et$, for some $e \in E(\mathcal{S})$. Equivalently, we can define it as $s \leqslant t \iff s= tf \iff s = ss^{-1} t \iff s =  st^{-1}t$, for some $f \in E(\mathcal{S})$. This is the so-called \emph{natural partial order} on $\mathcal{S}$. Observe that if $s \leqslant t$, then $s$ and $t$ are \emph{parallel} in the sense that both $s$ and $t$ are morphisms with the same source and same target. With this, define a \emph{congruence} $\sigma$: $(s,t) \in \sigma \iff \exists r \in \mathcal{S}$ such that $r \leqslant s,t$, which is called the $\sigma$-congruence, and its classes the $\sigma$-classes. Furthermore, its quotient $\mathcal{S}/\sigma$ is a groupoid called the \emph{maximum groupoid image} of $\mathcal{S}$ and denoted by $\mathcal{G}(\mathcal{S})$. For $s \in \mathcal{S}$, $\bar{s}$ denotes the $\sigma$-class of $s$. It is readily seen that $(\bar{s})^{-1} = \overline{s^{-1}}.$

An \emph{$F$-inverse semigroupoid} is an inverse semigroupoid every $\sigma$-class of which has a greatest element.

\begin{rem}
    Every $F$-inverse semigroupoid is unital. Indeed, it is well known that an $F$-inverse semigroup is a monoid. Since all elements of a $\sigma$-class of an $F$-inverse semigroupoid $\mathcal{S}$ are parallel, then if we take an object $A$ of $\mathcal{S}$ the set $\operatorname{End}(A)$ is an $F$-inverse semigroup, which has to be a monoid, so that $\mathcal{S}$ is unital.
\end{rem}

In what follows, $\mathcal{F}$ denotes the category of $F$-inverse semigroupoids and whose morphisms are the homomorphisms of $F$-inverse semigroupoids which maps the greatest element of a $\sigma$-class to the greatest element of a $\sigma$-class. Observe that any morphism $\theta : \mathcal{S}_1 \to \mathcal{S}_2 $ in  $\mathcal{F}$ sends a unity element of $\mathcal{S}_1$ to a unity element of $\mathcal{S}_2$, so that $\theta $ is a functor between categories.

\section{Partial actions}\label{sec:PartialActions}

Recall that a \emph{partial action} $\alpha$ of a groupoid $\mathcal{G}$ on a set $X$ is a pair $((D_g)_{g \in \mathcal{G}}, \{ \alpha_g \}_{g \in \mathcal{G}})$, in which $D_g \subseteq X$ and $\alpha_g: D_{g^{-1}} \to D_g$ is a bijection, for all $g \in \mathcal{G}$; satisfying the following conditions:
\begin{enumerate}[leftmargin=1.5cm,label=(PA\arabic*)]
    \item $\alpha_{\mathfrak e} = {\operatorname{id}}_{D_{\mathfrak e}}$, for all ${\mathfrak e} \in \mathcal{G}^{(0)}$;
    \item $D_g \subseteq D_{gg^{-1}}$, for all $g \in \mathcal{G}$;
    \item $\alpha_h^{-1}(D_{g^{-1}} \cap D_h) = D_{h^{-1}} \cap D_{(gh)^{-1}}$, for all $g,h$ such that $\exists gh$; 
    \item $\alpha_g(\alpha_h(x)) = \alpha_{gh}(x)$, for all $x \in D_{h^{-1}} \cap D_{(gh)^{-1}}$ and $\exists gh$;
    \item $X = \bigcup_{\mathfrak e \in \mathcal{G}^{(0)} }D_{\mathfrak e}$.
\end{enumerate}

Furthermore, we say that the partial action is \emph{global} if $D_g = D_{gg^{-1}}$, for all $g \in \mathcal{G}$.

% The condition $X = \bigcup_{s \in S} D_s$ can be {\color{red}... continuar}

The condition $\bigcup_{\mathfrak e \in \mathcal{G}^{(0)} }D_{\mathfrak e} = X$ is not particularly restrictive. If it does not hold, $X$ can be replaced with the union of the sets $D_{\mathfrak e}$, obtaining a partial action of $\mathcal{G}$ on $\bigcup_{\mathfrak e \in \mathcal{G}^{(0)} }D_{\mathfrak e}$.

A partial action of $\mathcal{G}$ on $\Lambda$ is a set-theoretic partial action of $\mathcal{G}$ on $\Lambda$ such that, for every $g \in \mathcal{G}$, the subset $D_g$ is an ideal of $\Lambda$ and $\alpha_g : D_{g^{-1}} \to D_g$ is an isomorphism of semigroupoids.

\begin{defn} A \emph{unital partial action} of $\mathcal{G}$ on $\Lambda$ is a partial action satisfying:
%\begin{enumerate}[leftmargin=1.5cm,label=(UPA\arabic*)]
 %   \item $\alpha_{\mathfrak e} = \operatorname{id}_\Lambda$, for every ${\mathfrak e} \in \mathcal{G}^{(0)}$ {\color{red}??}
 
 \hspace*{5mm} (UPA) $D_g$ is a unital ideal of $\Lambda$, $\forall g \in \mathcal{G}$.
%\end{enumerate}
\end{defn}

Observe that, given a unital partial action of $\mathcal{G}$ on $\Lambda$, for each $g \in \mathcal{G}$, \[D_g = \bigsqcup D_{g,\epsilon},\] where $\epsilon$ runs over $D_g^{(0)}$. Obviously the generator of the principal order ideal $D_{g,\epsilon}$ of $\Lambda_\epsilon$ is the unity element of $D_{g,\epsilon}$ when the last is considered as a monoid. We denote it as $1_{g,\epsilon}$.

Observe that a unital partial action of a $\mathcal{G}$ on $\Lambda$, as defined above, is an order partial action of $\mathcal{G}$ on $\Lambda$ as defined in \cite{tdmv2025ptheoinvsemigpd}.

% \begin{defn}
    Given a unital partial action $\alpha$ of a groupoid $\mathcal{G}$ on an idempotent inverse category $\Lambda$, we are going to define the \emph{semidirect product} $\Lambda \rtimes_\alpha \mathcal{G}$ as follows. Consider the set of symbols \[\Lambda \rtimes_\alpha \mathcal{G} = \{ \lambda\delta_g \mid \lambda \in D_g\},\] with partially defined product \[\lambda\delta_g \cdot \mu\delta_h : = \alpha_g(\alpha_g^{-1} (\lambda)\mu) \delta_{gh},\] if $\exists gh$, $\exists \alpha_g^{-1} (\lambda)\mu$.
% \end{defn}

Let $\epsilon_\lambda = \mathbf{s}(\alpha_g^{-1}(\lambda)) \in D_{g^{-1}}^{(0)}$. Then the existence of the product $\alpha_g^{-1} (\lambda)\mu$ implies that $\epsilon_\lambda = \mathbf{s}(\mu)= \mathbf{t}(\mu)$. Since $\alpha$ is unital, $D_{g^{-1},{\epsilon_\lambda}} = 1_{g^{-1},\epsilon_\lambda} \Lambda_{\epsilon_\lambda}$. Then
\begin{equation}\label{eq:MultiplicationFormula}
\alpha_g(\alpha_g^{-1} (\lambda)\mu) \delta_{gh} = \alpha_g(\alpha_g^{-1} (\lambda)1_{g^{-1},\epsilon_\lambda}\mu) \delta_{gh} =\alpha_g(\alpha_g^{-1} (\lambda))\alpha_g(1_{g^{-1},\epsilon_\lambda}\mu) \delta_{gh} = \lambda\alpha_g(1_{g^{-1},\epsilon_\lambda}\mu) \delta_{gh}.
\end{equation}

Observe that the associativity of the partial product on the set $\Lambda\rtimes_\alpha \mathcal{G}$ follows from \cite[Theorem 4.5]{tdmv2025ptheoinvsemigpd}. Note that $\forall \lambda\delta_g \in \Lambda\rtimes_\alpha \mathcal{G}$ and $\forall \mu\delta_\omega \in \Lambda\rtimes_\alpha \mathcal{G}$ with $\omega \in \mathcal{G}^{(0)}$, the product $\mu\delta_\omega \cdot\lambda\delta_g$ exists if, and only if, $\omega = gg^{-1}$ and $\exists \mu \lambda$. If this holds then  $\lambda \in D_g \subseteq D_{gg^{-1}} = D_\omega$ and \begin{equation}\label{eq:mulambdadeltag}\mu\delta_\omega \lambda \delta_g = \mu \alpha_\omega(\lambda) \delta_{\omega g} = \mu\lambda \delta_g.\end{equation}

In particular, if $\lambda \in D_{g,\epsilon} \subseteq D_{\omega,\epsilon}$, with $\epsilon \in D_g^{(0)} \subseteq D_\omega^{(0)}$, then \[1_{\omega,\epsilon}\delta_\omega \lambda \delta_g = 1_{\omega,\epsilon} \lambda \delta_g = \lambda \delta_g,\] so that $\lambda \delta_g$ possesses a left unit $1_{\omega,\epsilon}\delta_\omega$. Now, let $\omega' = g^{-1}g$. Then
\[\lambda\delta_g 1_{\omega',\epsilon_\lambda}\delta_{\omega'} = \lambda\alpha_g(1_{g^{-1},\epsilon_\lambda}1_{\omega',\epsilon_\lambda})\delta_{g\omega'} = \lambda\alpha_g(1_{g^{-1},\epsilon_\lambda})\delta_{g\omega'} = \lambda 1_{g,\epsilon} \delta_g = \lambda \delta_g,
\] since $\alpha_g$ sends the unit element of $D_{g^{-1},\epsilon_\lambda}$ to the unit element of $D_{g,\epsilon}$. Thus $\lambda\delta_g$ has also a right unit $1_{\omega',\epsilon_\lambda}\delta_{\omega'}$.

Now the set $\Lambda \rtimes_\alpha \mathcal{G}$ can be considered as the set of morphisms of a category whose objects are the elements of the form $1_{\omega,\epsilon}\delta_\omega$ where $\epsilon \in D_\omega^{(0)}$, and we denote this category by the same symbol $\Lambda \rtimes_\alpha \mathcal{G}$. Thus
\begin{equation}\label{eq:Eprodsemidir}
    (\Lambda \rtimes_\alpha \mathcal{G})^{(0)} = \{ 1_{\omega,\epsilon}\delta_\omega \mid \epsilon \in D_\omega^{(0)}, \omega \in {\mathcal G}^{0} \}.
\end{equation}

Observe that, in this case, we identify the set of the objects of the category with the set of its morphisms. Thus $\Lambda \rtimes_\alpha \mathcal{G}$ is a unital semigroupoid. Moreover, by \cite[Theorem 4.5]{tdmv2025ptheoinvsemigpd} $\Lambda\rtimes_\alpha \mathcal{G}$ is an inverse semigroupoid. In particular, 
\begin{equation}\label{eq:inverseFormula}
(\lambda\delta_g)^{-1} = \alpha_{g^{-1}}(\lambda)\delta_{g^{-1}}.
\end{equation}

\begin{prop}\label{prop:F-inverseSemidirect}
    The semidirect product $\Lambda\rtimes_\alpha \mathcal{G}$ is an $F$-inverse semigroupoid.
\end{prop}
\begin{proof}
    We know already that $\Lambda\rtimes_\alpha \mathcal{G}$ is an inverse semigroupoid. Note that the set of idempotents of $\Lambda\rtimes_\alpha \mathcal{G}$ is \begin{equation}\label{eq:idempsemidirect}
        E(\Lambda\rtimes_\alpha \mathcal{G}) = \{ \lambda\delta_\omega \mid \lambda \in D_\omega\}_{\omega \in \mathcal{G}^{(0)}}.
    \end{equation}

    Indeed, since $\Lambda\rtimes_\alpha \mathcal{G}$ is an inverse semigroupoid, each idempotent is of the form $\lambda\delta_g(\lambda\delta_g)^{-1}$, with $\lambda\in D_g$. Then, \[\lambda\delta_g \alpha_{g^{-1}}(\lambda)\delta_{g^{-1}} = \lambda \alpha_g(\alpha_g^{-1}(\lambda))\delta_{gg^{-1}} = \lambda^2\delta_{gg^{-1}} = \lambda\delta_{gg^{-1}}.\]

    In particular, taking $g = \omega \in \mathcal{G}^{(0)}$ we obtain the element $\lambda\delta_\omega$ with $\lambda \in D_\omega$, proving \eqref{eq:idempsemidirect}. 

    It follows from \eqref{eq:mulambdadeltag} that $\mu\delta_h \leqslant \lambda\delta_g \iff h=g$ and $\mu\leqslant\lambda$.

    Let $D_{g,\epsilon} \subseteq D_g$ be the ideal of $\Lambda_\epsilon$ that contains $\lambda$. Since $D_{g,\epsilon}$ is an order ideal, we obtain that the $\sigma$-class of $\lambda\delta_g$ is \[D_{g,\epsilon}\delta_g = \{ \mu \delta_g \mid \mu \in D_{g,\epsilon}\}.\]

    Since $D_{g,\epsilon}$ is generated by $1_{g,\epsilon}$ it follows that $1_{g,\epsilon}\delta_g$ is the greatest element of the $\sigma$-class of $\lambda\delta_g$. Consequently, $\Lambda\rtimes_\alpha \mathcal{G}$ is $F$-inverse.
\end{proof}

% It is easy to see that \begin{equation}\label{eq:Eprodsemidir}
%     (\Lambda \rtimes_\alpha \mathcal{G})^{(0)} = \{ 1_{\omega,\epsilon}\delta_\omega \mid \epsilon \in D_\omega^{(0)} \}.
% \end{equation}

Let $\mathcal{G}$ and  $\mathcal{H}$  be groupoids, $\Lambda$ and $\Pi$   unital idempotent inverse semigroupoids,  $\alpha = \{ \alpha_g : D_{g^{-1}} \to D_g \mid g \in \mathcal{G}, D_g \subseteq \Lambda \}$  a unital partial action of  $\mathcal{G}$ on $\Lambda$ and $\beta = \{ \beta_g : \bar{D}_{g^{-1}} \to \bar{D}_g \mid g \in \mathcal{G}, \bar{D}_g \subseteq \Pi \}$  that of  $\mathcal{H}$ on  $\Pi$. A \emph{morphism} $\alpha \to \beta$ is a pair $(\theta, \phi )$, where   $\theta : \Lambda \to \Pi$ is a homomorphism of  semigroupoids and $\phi : \mathcal{G} \to \mathcal{H}$ is that  of groupoids , which for every $g \in \mathcal{G}$ satisfies \begin{equation}\label{eq:quadradocomm}
    \theta(D_g) \subseteq \bar{D}_{\phi(g)} \quad \text{and} \quad \theta \circ \alpha_g = \beta_{\phi(g)} \circ \theta, \text{ on } D_{g^{-1}}.
\end{equation} Observe that this means that the following diagram commutes:\[
\begin{tikzcd}
    D_{g^{-1}} \arrow[r, "\theta"] \arrow[d, "\alpha_g"'] & \theta(D_{g^{-1}}) \arrow[d, "\beta_{\phi(g)}"] \arrow[r, phantom, "\subseteq"] & \bar{D}_{\phi(g^{-1})} \\
    D_g \arrow[r, "\theta"] & \theta(D_g) \arrow[r, phantom, "\subseteq"] & \bar{D}_{\phi(g)}
\end{tikzcd}
\]

We say that the morphism is \emph{unital} if, $\forall g \in \mathcal{G}$, the restriction of $\theta$ to $D_g$ is a functor of categories, in particular,  it respects their unity elements.

It is easy to see that unital partial actions of groupoids on unital idempotent inverse semigroupoids and their unital morphisms form a category, which we denote by $\mathcal{UP}.$

%$\mathcal{I}$.

\section{The functors $F$ and $K$}\label{sec:FunctorsFK}

We shall define a functor $F: \mathcal{UP} \to \mathcal{F}$ as follows. Given a unital partial action $\alpha$ of $\mathcal{G}$ on $\Lambda$, we set $F(\alpha) = \Lambda \rtimes_\alpha \mathcal{G}$. Moreover, if $\beta$ is a unital partial action of a groupoid $\mathcal{H}$ on a unital idempotent inverse semigroupoid $\Pi$, for a morphism $(\theta , \phi) : \alpha \to \beta$, we define the mapping
\[\begin{array}{rcl}
    F(\theta , \phi ) : \Lambda \rtimes_\alpha \mathcal{G} & \to & \Pi \rtimes_\beta \mathcal{H}, \\
    \lambda\delta_g & \mapsto & \theta(\lambda) \delta_{\phi(g)}.
\end{array}\] We check that $F(\theta , \phi )$ is a morphism in the category $\mathcal{F}$. 
Indeed, on the one hand, assuming that $\lambda\delta_g \mu\delta_h$ exists, we have that 
\[\lambda\delta_g \mu\delta_h = \alpha_g(\alpha_{g^{-1}}(\lambda)\mu)\delta_{gh} \xrightarrow{F(\theta,\phi)} \theta(\alpha_g(\alpha_{g^{-1}}(\lambda)\mu))\delta_{\phi(gh)} = \beta_{\phi(g)}(\theta(\alpha_{g^{-1}}(\lambda)\mu))\delta_{\phi(gh)}\] \[= \beta_{\phi(g)}(\theta(\alpha_{g^{-1}}(\lambda))\theta(\mu))\delta_{\phi(gh)} = \beta_{\phi(g)}(\beta_{\phi(g^{-1})}(\theta(\lambda)) \theta(\mu))\delta_{\phi(g)\phi(h)}, \]
on the other hand
\[\theta(\lambda)\delta_{\phi(g)} \theta(\mu)\delta_{\phi(h)} = \beta_{\phi(g)}(\beta^{-1}_{\phi(g)}(\theta(\lambda))\theta(\mu))\delta_{\phi(g)\phi(h)} = \beta_{\phi(g)}(\beta_{\phi(g^{-1})}(\theta(\lambda)) \theta(\mu))\delta_{\phi(g)\phi(h)},\]
which shows that $F(\theta , \phi )$ is a morphism of semigroupoids.

Observe next that \[1_{g,\epsilon}\delta_g \xrightarrow{F(\theta , \phi )} \theta(1_{g,\epsilon})\delta_{\phi(g)} = 1_{\phi(g),\theta(\epsilon)}\delta_{\phi(g)},\]

thanks to the fact that $\theta$ is unital. This shows that $F(\theta , \phi )$ sends the greatest element of a $\sigma$-class to the greatest element of a $\sigma$-class. In particular, \[1_{\omega,\epsilon}\delta_g \xrightarrow{F(\theta,  \phi )} 1_{\phi(\omega),\theta(\epsilon)}\delta_{\phi(g)},\] which proves that $F(\theta , \phi )$ respects their unity elements (see \eqref{eq:Eprodsemidir}). Thus, $F(\theta , \phi )$ is a morphism in $\mathcal{F}$, as desired. It is readily seen that we have a functor $F : \mathcal{UP} \to \mathcal{F}$.

We now construct a functor $K : \mathcal{F} \to \mathcal{UP}$. Let $\mathcal{S}$ be an $F$-inverse semigroupoid and consider the groupoid $\mathcal{G} : = \mathcal{S}/\sigma$ and the meet semilattice $E(\mathcal{S}) = \bigsqcup_{\epsilon \in \mathcal{S}^{(0)}} E(\mathcal{S})_\epsilon $. 

For each $g \in \mathcal{G}$, let $m_g$ denote the greatest element of the $\sigma$-class  $g$. It readily follows from $(\bar{s})^{-1} = \overline{s^{-1}}$ that $(m_g)^{-1} = m_{g^{-1}}$. Set $$D_g : = \{e \in E(\mathcal{S}) \mid e \leqslant m_gm_g^{-1}\}.$$ Moreover, if $e \in D_{g^{-1}}$, then $m_gem_{g^{-1}} \leqslant m_g(m_{g^{-1}}m_g)m_{g^{-1}} = m_gm_{g^{-1}}$, so $m_gem_{g^{-1}} \in D_g$. Thus, the function $$\alpha_g : D_{g^{-1}} \to D_g$$ given by $$\alpha_g(e) = m_gem_{g^{-1}},$$ is well-defined and  easily seen to be  a bijection between the order ideals $D_{g^{-1}}$ and $D_g$. Now we show that the pair $((D_g)_{g \in \mathcal{G}}, \{ \alpha_g \}_{g \in \mathcal{G}})$ is a partial action.

Observe that, since $\mathcal{S}$ is an $F$-inverse semigroupoid, each $\omega \in \mathcal{G}^{(0)}$  is the $\sigma$-class of the idempotents of $\operatorname{End}_{\mathcal{S}}(\epsilon)$, for some object $\epsilon \in \mathcal{S}^{(0)}$. Because $\operatorname{End}_{\mathcal{S}}(\epsilon)$ is a monoid, the greatest element $m_{\omega}$  of the $\sigma$-class  $\omega$ is the unity element of $\operatorname{End}_{\mathcal{S}}(\epsilon)$. Observe also that $\forall g,h \in \mathcal{G}$ we have that \begin{equation}\label{eq:mgprep}
    m_{g^{-1}}m_gm_h = m_{g^{-1}}m_{gh}.
\end{equation} Indeed, $m_{g^{-1}}m_gm_h \leqslant m_{g^{-1}}m_{gh} = m_{g^{-1}}m_gm_{g^{-1}}m_{gh} \leqslant m_{g^{-1}}m_gm_h$. The sequence of inequalities implies the desired equality.

\begin{enumerate}[leftmargin=1.5cm,label=(PA\arabic*)]
    \item We need to show that $\alpha_{\omega} = {\operatorname{id}}_{D_{\omega}}$, for all $\omega \in \mathcal{G}^{(0)}$. In order to see this first observe that $m_{\omega^{-1}} = m_\omega$, for $\omega \in \mathcal{G}^{(0)}$. Then $D_\omega = \{e \in E(\mathcal{S}) \mid  e \leqslant m_\omega \} = E(\mathcal{S})_\epsilon$, with $\epsilon = \mathbf{s}(m_{\omega}) = \mathbf{t}(m_{\omega}) =  \mathbf{s}(e) = \mathbf{t}(e)$.

Moreover, $\alpha_\omega(e) = m_\omega e m_{\omega^{-1}} = e$, $\forall e \in D_\omega$, as desired.

    \item states that $D_g \subseteq D_{gg^{-1}}$, for all $g \in \mathcal{G}$. As it was mentioned above, $m_{gg^{-1}}$ is a unity element and thus 
    
    $D_{gg^{-1}} = \{e \in E(\mathcal{S}) \mid e \leqslant m_{gg^{-1}}\}$. Then the inequality $m_gm_g^{-1} \leqslant m_{gg^{-1}}$ implies $D_g \subseteq D_{gg^{-1}}$.

    \item We need to check that $\alpha_h^{-1}(D_{g^{-1}} \cap D_h) = D_{h^{-1}} \cap D_{(gh)^{-1}}$, for all $g,h$ such that $\exists gh$. Note that 

$D_{g^{-1}} \cap D_h = \{e \in E(\mathcal{S}) \mid e \leqslant (m_{g^{-1}}m_{g^{-1}}^{-1}), (m_hm_h^{-1})\}$.

For $e \in D_h \cap D_{g^{-1}}$, we have $\alpha_h^{-1}(e) = m_h^{-1}em_h$ and, since $e \leqslant m_hm_h^{-1}$, then $m_h^{-1}em_h \leqslant m_h^{-1}m_hm_h^{-1}m_h = m_h^{-1}m_h$; that is $\alpha_h^{-1}(e) \in D_{h^{-1}}$.

Likewise, since $e \leqslant m_{g^{-1}}m_g$, then $\alpha_h^{-1}(e) = m_h^{-1}em_h \leqslant m_h^{-1}m_{g^{-1}}m_gm_h \leqslant m_{h^{-1}g^{-1}}m_{gh}$; that is $\alpha_h^{-1}(e) \in D_{(gh)^{-1}}$.

% $m_gm_h \leqslant m_{gh}$
    
    \item In order to see that  $\alpha_g(\alpha_h(x)) = \alpha_{gh}(x)$, for all $x \in D_{h^{-1}} \cap D_{(gh)^{-1}}$ and $\exists gh$ observe that,
since $x \in D_{h^{-1}} \cap D_{(gh)^{-1}}$ we have both $x \leqslant m_{h^{-1}}m_h$ and $x \leqslant m_{gh}m_{(gh)^{-1}}$. So,

$\begin{array}{rcl}
\alpha_g(\alpha_h(x)) & = & m_g(m_hxm_{h^{-1}})m_{g^{-1}} \\
& = & m_g(m_hm_{h^{-1}}m_hxm_{h^{-1}}m_hm_{h^{-1}})m_{g^{-1}}  \\
& \stackrel{\eqref{eq:mgprep}}{=} & m_{gh}m_{h^{-1}}m_hxm_{h^{-1}}m_hm_{(gh)^{-1}} \\
& = & m_{gh}xm_{(gh)^{-1}} = \alpha_{gh}(x).
\end{array}$

    \item To show that $E(\mathcal{S}) = \bigcup_{g \in \mathcal{G}} D_g$, we note $D_\omega = E(\mathcal{S})_\epsilon \implies \bigcup_{\omega \in \mathcal{G}^{(0)}} D_\omega = \bigcup_{\epsilon \in \mathcal{S}^{(0)}} E(\mathcal{S})_\epsilon = E(\mathcal{S})$ and we have the desired equality.
\end{enumerate}
Thus we have a partial action, which is obviously unital.

Let   $\mathcal{S}$ and $\mathcal{T}$ be $F$-inverse semigroupoids and $\theta :  \mathcal{S} \to \mathcal{T}$ a morphism in ${\mathcal F}$. Denote by the same symbol $\theta$ the restriction  of $\theta$ to the idempotents, so that we have a morphism $\theta : E(\mathcal{S}) \to E(\mathcal{T})$ which is still in $\mathcal{F},$ i.e. it is homomorphism of $F$-inverse semigroupoids that maps  the greatest element of a $\sigma$-class to the greatest element of a $\sigma$-class. Denote by $\mathcal{G}_{\mathcal S}$ (respectively,  $\mathcal{G}_{\mathcal T}$) the maximum groupoid image of $\mathcal{S}$ (respectively, $\mathcal{T}$) and let  $\phi : \mathcal{G}_\mathcal{S} \to \mathcal{G}_\mathcal{T}$ be the mapping  given by $\phi(\bar{s}) = \overline{\theta(s)}$. Then  $\phi$ is a morphism of groupoids:  $\phi(\bar{s}\bar{t}) = \phi(\overline{st}) = \overline{\theta(st)} = \overline{\theta(s)\theta(t)} = \overline{\theta(s)} \,\overline{\theta(t)} = \phi(\bar{s})\phi(\bar{t})$.

We now show that the pair $(\theta , \phi)$ satisfies \eqref{eq:quadradocomm}. Indeed, let $\alpha ^{\mathcal S} = \{ \alpha ^{\mathcal S}_g : D_{g^{-1}} \to D_g \mid g \in \mathcal{G}_{\mathcal{S}}  \}$  be the unital partial action of  $\mathcal{G}_{\mathcal{S}}$ on $E({\mathcal{S}})$  and  $\alpha ^{\mathcal T} = \{ \alpha ^{\mathcal T}_h : \bar{D}_{h^{-1}} \to \bar{D}_h \mid h \in \mathcal{G}_{\mathcal{T}} \}$  that of  $\mathcal{G}_{\mathcal{T}}$ on $E({\mathcal{T}}),$ both obtained from   $\mathcal{S}$ and $\mathcal{T}$, respectively, by the procedure above. Then it is readily seen that $\theta (D_g) \subseteq \bar{D}_{\phi(g)}$ for all $g \in \mathcal{G}_{\mathcal{S}}$. Moreover,   
for any $e \in D_{g^{-1}}$, we have 
\[   \theta \circ \alpha ^{\mathcal S}_g(e)  =  \theta(m_g em_{g^{-1}}) 
      =  \theta(m_g)\theta(e)\theta(m_{g^{-1}}) 
      =  M_{\phi(g)}\theta(e)M_{\phi(g^{-1})} 
      =  \alpha ^{\mathcal T}_{\phi(g)} \circ \theta(e),\] 
 where $m_g$ is the greatest element of the $\sigma$-class of $g$ and $M_{\phi(g)}$ is the greatest element of the $\sigma$-class of $\phi(g)$. Hence, $(\theta , \phi)$ satisfies \eqref{eq:quadradocomm}, as desired. Furthermore, $$\theta (m_g m^{-1}_g)= \theta (m_g) \theta (m^{-1}_g)= M_{\phi(g)} M^{-1}_{\phi(g)},$$ thanks to the fact that $\theta $ respects the greatest elements of $\sigma$-classes. Therefore, the morphism $(\theta, \phi)$ is unital.  Consequently, $(\theta, \phi)$ is a morphism in $\mathcal{UP}$, and we have a functor $K : \mathcal{F} \to \mathcal{UP}$.

 %$ = \overline{\theta(s)}$. % Now the other path of the diagram is $\beta_{\phi(g)}\circ \theta(e) = M_{\phi(g)}\theta(e)M_{\phi(g)^{-1}} = M_{\overline{\theta(s)}} \, \theta(e) \, M_{\overline{\theta(s^{-1})}}$.

% morphism $\theta : \mathcal{S} \to \mathcal{T}$ and define $K(\theta) : K(\mathcal{S}) \to K(\mathcal{T})$ 

Observe that in the above construction of a unital partial action from $\mathcal{S}$ we have the identification $\mathcal{G}^{(0)}= \mathcal{S}^{(0)}$, so that  $\mathcal{G}^{(0)}= E(\mathcal{S})^{(0)},$ and each ideal $D_g$ has a single object, i.e. for every $g\in \mathcal{G}$ the set  $D_g$ is a unital ideal of the monoid   $E({\mathcal S})_{\omega}$, where $\omega = g g^{-1}$. Moreover, since, for any $\omega \in \mathcal{G}^{(0)}$ the element $m_{\omega}$ is the unity element of $\operatorname{End}_{\mathcal{S}}(\omega)$,  we also have that $D_{\omega} =E(\mathcal{S})_{\omega} .$ For this reason we shall consider the following subcategory of $\mathcal{UP}$.

Denote by $\mathcal I$ the full subcategory of $\mathcal{UP}$ whose objects are those unital partial actions of groupoids on unital idempotent inverse semigroupoids
${\mathcal G} \stackrel{\alpha}{\curvearrowright} {\Lambda}$, for which there is a bijection $\xi :\mathcal{G}^{(0)}\to{\Lambda}^{(0)}$ such that $D_g$ is an  order ideal  of $\Lambda _{\xi (g g^{-1})}$ for every 
 $g\in \mathcal{G}$ and, moreover, $D_{\omega} = \Lambda_{\xi(\omega)} $ for every $ \omega \in \mathcal{G}^{(0)}$. For such a given  partial action, in order to simplify the notation, it will be convenient for us to identify $\mathcal{G}^{(0)}$ with ${\Lambda}^{(0)}$.
 In particular, since $\alpha$ is unital, we have that $D_g = 1_g \Lambda _{g g^{-1}} ,$ and the multiplication formula  \eqref{eq:MultiplicationFormula} in $\Lambda \rtimes_\alpha \mathcal{G}$ simplifies as follows: suppose that $\lambda\delta_g \cdot \mu\delta_h$ exists, i.e.  
  $\exists gh$, $\exists \alpha_g^{-1} (\lambda)\mu$, then
\begin{equation*}\label{eq:MultiplicationFormula2}
\alpha_g(\alpha_g^{-1} (\lambda)\mu) \delta_{gh} = \alpha_g(\alpha_g^{-1} (\lambda)1_{g^{-1}}\mu) \delta_{gh} =\alpha_g(\alpha_g^{-1} (\lambda))\alpha_g(1_{g^{-1}}\mu) \delta_{gh} = \lambda\alpha_g(1_{g^{-1}}\mu) \delta_{gh}.
\end{equation*}

In view of the above discussion, we have the functors $K : \mathcal{F} \to \mathcal{I}$ and
 $F: \mathcal{I} \to \mathcal{F}.$

\section{The equivalence of the categories $\mathcal F$ and $\mathcal I$}\label{sec:EquivalenceCategories}

We now show that the functors $F$ and $K$ are mutually inverse, up to natural isomorphisms.

\begin{prop} Let $S$ be an $F$-inverse semigroupoid and ${\mathcal G} \stackrel{\alpha}{\curvearrowright} E({\mathcal S})$ be the partial action constructed above. Then 
the function $\varphi _{\mathcal S}: E(\mathcal{S}) \rtimes_\alpha \mathcal{G} \to  \mathcal{S}$, given by $\varphi_{\mathcal S}(e\delta_g) = em_g$, is an isomorphism of $F$-inverse semigroupoids, which is natural in ${\mathcal S}$. %\begin{array}[t]{rcl}
%     \varphi _{\mathcal S}: E(\mathcal{S}) \rtimes_\alpha \mathcal{G} & \to & \mathcal{S} \\
%      e\delta_g & \mapsto & em_g
% \end{array}
\end{prop}
\begin{proof}
    Recall that the notation $e\delta_g$ means that $e\in D_g$, that is $e \leqslant m_gm_{g^{-1}}$. Then $e= e m_g m^{-1}_g$, in particular, $\exists em_g$ and $\varphi_{\mathcal{S}}$ is well-defined.  We first show that $\varphi_{\mathcal{S}}$ is a morphism. Let $e\delta_g, f\delta_h \in E(\mathcal{S} \rtimes_\alpha \mathcal{G})$ be such that $\exists (e\delta_g) \cdot ( f\delta_h)$. Then $\exists m_g f$, $\exists f m^{-1}_g$ and   \[\begin{array}[t]{rcl}
        \varphi_{\mathcal{S}}(e\delta_g \cdot f\delta_h) & = & \varphi_{\mathcal{S}}(\alpha_g(\alpha_g^{-1}(e)f)\delta_{gh}) \\
         & = & \varphi_{\mathcal{S}}(\alpha_g(m_g^{-1}em_gf) \delta_{gh}) \\
         & = & \varphi_{\mathcal{S}}(m_gm_g^{-1}em_gfm_g^{-1} \delta_{gh}) \\
         & = & \varphi_{\mathcal{S}}(em_gm_g^{-1}m_gfm_g^{-1} \delta_{gh}) \\
         & = & \varphi_{\mathcal{S}}(em_gfm_g^{-1} \delta_{gh}) \\
         & = & em_gfm_g^{-1} m_{gh};
    \end{array} \qquad \begin{array}[t]{rcl}
        \varphi_{\mathcal{S}}(e\delta_g)\varphi_{\mathcal{S}}(f\delta_h) & = & em_gfm_h \\
         & = & em_gm_g^{-1}m_gfm_h \\
         & = & em_gfm_g^{-1}m_gm_h \\
         & \stackrel{\eqref{eq:mgprep}}{=} & em_gfm_g^{-1} m_{gh}.
    \end{array}\]

    Now we prove that $\varphi_{\mathcal{S}}$ has an inverse.
       Define the function $$\psi: \mathcal{S} \to E(\mathcal{S}) \rtimes_\alpha \mathcal{G}$$ by setting  $\psi(s) = ss^{-1}\delta_g$, with $g= \bar{s}$. It is well-defined, as  $s \leqslant m_g$  implies $ss^{-1} \leqslant m_gm_{g^{-1}}$ and $ss^{-1} \in D_g$, so $\psi(s) \in E(\mathcal{S}) \rtimes_\alpha \mathcal{G}$.
    Taking $e\delta_g \in E(\mathcal{S})\rtimes_\alpha \mathcal{G}$, we see that 
    $$\psi \circ \varphi_{\mathcal{S}} (e\delta_g) = \psi(em_g) = em_gm_g^{-1}e\delta_g = e\delta_g.$$

    On the other hand, for any $s \in \mathcal{S}$, we have $s \leqslant m_g$, thus $s = ss^{-1}m_g$. Then for such an element we obtain $$\varphi_{\mathcal{S}} \circ \psi(s) = \varphi_{\mathcal{S}}(ss^{-1}\delta_g) = ss^{-1}m_g = s,$$ showing that $\psi$ is the inverse of $\varphi_{\mathcal{S}} .$

    Finally, suppose that $\theta : \mathcal S \to  \mathcal T$ is a morphism in $\mathcal F.$ Applying the functor $K$ to $\theta$ we obtain a morphism of unital partial actions  $(\theta , \phi ) : \alpha ^{\mathcal S} \to \alpha ^{\mathcal T},$ as defined above. In order to establish the naturality in $\mathcal{S}$, we show that the following diagram commutes:
    \[\begin{tikzcd}
      E(\mathcal{S})\rtimes \mathcal{G}_\mathcal{S} \ar[d, "{F(\theta,\phi)}"'] \ar[r, "{\varphi_{\mathcal{S}}}"] & \mathcal{S} \ar[d, "\theta"] \\ E(\mathcal{T})\rtimes \mathcal{G}_\mathcal{T} \ar[r, "{\varphi_{\mathcal{T}}}"'] & \mathcal{T}
    \end{tikzcd}\]

So, taking $e \delta_{\bar{s}} \in E(\mathcal{S})\rtimes \mathcal{G}_\mathcal{S}$, we first have:
    \[\theta \circ \varphi_\mathcal{S}(e \delta_{\bar{s}}) = \theta(em_{\bar{s}}) = \theta(e)\theta(m_{\bar{s}}) = \theta(e)m_{\overline{\theta(s)}},\] thanks to the fact that $\theta$ respects the greatest elements of $\sigma$-classes. Now following the other path: \[\varphi_\mathcal{T} \circ F(\theta, \phi)(e \delta_{\bar{s}}) = \varphi_\mathcal{T}(\theta(e)\delta_{\phi(\bar{s})}) = \theta(e)m_{\phi(\bar{s})},\] which gives the desired equality, since $\phi(\bar{s}) = \overline{\theta(s)}$, by the definition of $\phi : \mathcal{G}_\mathcal{S} \to \mathcal{G}_\mathcal{T}$.
\end{proof}

As an immediate consequence we obtain the following: 

\begin{cor}\label{cor:KF_nat_iso_id} The mapping $\varphi : \mathcal S \to \varphi _{\mathcal S}$ gives a natural isomorphism $ FK \cong 1_{\mathcal F}.$
\end{cor}

Now we are ready to proceed with the next: 

\begin{thrm}\label{teo:Equivalence} The functors $F$ and $K$ establish an equivalence between the categories $\mathcal I$ and $\mathcal F$.
\end{thrm}
\begin{proof}
    Let ${\mathcal G} \stackrel{\alpha}{\curvearrowright} \Lambda$ be a unital partial action of a groupoid $\mathcal{G}$ on a unital idempotent inverse semigroupoid $\Lambda$. Recall that $D_g = 1_g\Lambda_{gg^{-1}}$. Suppose, as above, that $\mathcal{G}^{(0)} = \Lambda^{(0)}$ and $D_{\omega} = \Lambda _{\omega}$ for every $\omega \in \mathcal{G}^{(0)}$, so that $\alpha \in \mathcal{I}$. The functor $F$ applied to $\alpha$ gives the   $F$-inverse semigroupoid $\Lambda \rtimes_\alpha \mathcal{G} = \{\lambda\delta_g \mid \lambda \in D_g\}$. Recall from \eqref{eq:Eprodsemidir} and \eqref{eq:idempsemidirect} that $(\Lambda \rtimes_\alpha \mathcal{G})^{(0)} = \{\lambda\delta_\omega \mid \omega \in D_g^{(0)}\}$ and $E(\Lambda \rtimes_\alpha \mathcal{G}) = \{\lambda\delta_\omega \mid \lambda \in D_\omega, \omega \in \mathcal{G}^{(0)}\}$.
    
    Now applying the functor $K$ to $\Lambda \rtimes_\alpha \mathcal{G}$, we obtain a unital partial action $\overline{\alpha}$ of the groupoid $\overline{\mathcal G} = (\Lambda \rtimes_\alpha \mathcal{G})/\sigma$ on the unital idempotent inverse semigroupoid $E(\Lambda \rtimes_\alpha \mathcal{G})$, with isomorphisms $\overline{\alpha}_{\overline{\lambda \delta_g}} : \overline{D}_{\overline{\lambda \delta_g}^{-1}} \to \overline{D}_{\overline{\lambda \delta_g}}$, where  \begin{equation}\label{eq:SigmaClasse}
    \overline{\lambda \delta_g} = \{ \mu\delta_g \mid \mu \in D_g \}\end{equation} and  $\overline{D}_{\overline{\lambda \delta_g}} = \{ e \in E(\Lambda \rtimes_\alpha \mathcal{G}) \mid e \leqslant m_{\overline{\lambda\delta_g}}m_{\overline{\lambda\delta_g}}^{-1} \}$, described as follows. Since $m_{\overline{\lambda\delta_g}} = 1_g\delta_g,$ then $$\overline{D}_{\overline{\lambda \delta_g}} = \{\lambda\delta_{gg^{-1}} \mid \lambda \in D_g\}$$ and \[\begin{array}[t]{rcl}
       \overline{\alpha}_{\overline{\lambda\delta_g}}(\lambda\delta_{g^{-1}g}) & = & m_{\overline{\lambda\delta_g}}(\lambda\delta_{g^{-1}g})m_{\overline{\lambda\delta_g}}^{-1} \\
        & = & 1_g \delta_g \lambda\delta_{g^{-1}g} 1_{g^{-1}}\delta_{g^{-1}} \\
        & = & 1_g \alpha_g(\lambda)\delta_{gg^{-1}g} 1_{g^{-1}}\delta_{g^{-1}} \\
        & = & \alpha_g(\lambda)\delta_g 1_{g^{-1}}\delta_{g^{-1}} \\
        & = & \alpha_g(\lambda)\delta_{gg^{-1}}.
    \end{array}\]

    We are going to define an isomorphism $(\theta _{\alpha} , \phi _{\alpha}): \overline{\alpha} \to \alpha$, where $\theta _{\alpha}: E(\Lambda \rtimes_\alpha \mathcal{G}) \to \Lambda$, given by $\theta _{\alpha}(\lambda\delta_{\omega}) = \lambda$, is a homomorphism of semigroupoids and $\phi _{\alpha}: \overline{\mathcal G} \to \mathcal{G}$, given by $\phi _{\alpha}(\overline{\lambda\delta_g}) = g$, is that of groupoids.  Moreover, both $\theta _{\alpha}$ and $\phi _{\alpha}$ are  isomorphisms thanks to the equalities   $D_{\omega} = \Lambda _{\omega},$ $(\omega \in \mathcal{G}^{(0)}),$ and  \eqref{eq:SigmaClasse}.  Clearly, $\theta _{\alpha}(\overline{D}_{\overline{\lambda\delta_g}}) = D_{g}$ and  consider  the following diagram
    \[\begin{tikzcd}
        \overline{D}_{\overline{\lambda\delta_g}^{-1}} \ar[r, "\theta _{\alpha}"] \ar[d, "{\overline{\alpha}_{\overline{\lambda\delta_g}}}"'] & D_{\phi_{\alpha}(\lambda\delta_g)^{-1}} = D_{\alpha_{g^{-1}}(\lambda)\delta_{g^{-1}}} = D_{g^{-1}} \ar[d, "{\alpha_g}"] \\
        \overline{D}_{\overline{\lambda\delta_g}} \ar[r, "\theta_{\alpha}"] & D_{\phi_{\alpha}(\lambda\delta_g)} = D_{g}.
    \end{tikzcd}\] Taking an arbitrary element 
    $\lambda\delta_{g^{-1}g}\in \overline{D}_{\overline{\lambda\delta_g}^{-1}} $ we have, on the one hand, that
     $\alpha_g \circ \theta _{\alpha}(\lambda\delta_{g^{-1}g}) = \alpha_g(\lambda)$, and on the other $\theta _{\alpha}\circ \overline{\alpha}_{\overline{\lambda\delta_g}}(\lambda\delta_{g^{-1}g}) = \theta_{\alpha}(\alpha_g(\lambda)\delta_{gg^{-1}}) = \alpha_g(\lambda)$, showing that the diagram is commutative.  Consequently, 
 $(\theta_{\alpha} , \phi_{\alpha})$ is, in fact, a morphism of unital partial actions, which is an isomorphism, as so are $\theta _{\alpha}$ and $\phi _{\alpha}$.

It remains to check that the mapping $\alpha \leadsto (\theta _{\alpha}, \phi _{\alpha})$ is  natural, so that we have a  natural isomorphism $KF \cong 1_{\mathcal I}.$  
 Let  ${\mathcal G} \stackrel{\alpha}{\curvearrowright} \Lambda$  and $\mathcal{H} \stackrel{\beta}{\curvearrowright} \Pi$ be objects in $\mathcal I$, 
  $\alpha = \{ \alpha_g : D_{g^{-1}} \to D_g \mid g \in \mathcal{G}, D_g \subseteq \Lambda \}$, $\beta = \{ \beta_g : \bar{D}_{g^{-1}} \to \bar{D}_g \mid g \in \mathcal{G}, \bar{D}_g \subseteq \Pi \}$, and  
  $(\theta, \phi ): \alpha \to \beta$ be a morphism. In particular,  \eqref{eq:quadradocomm} is satisfied. Then $KF (\theta, \phi )$ is the morphism $ (\tilde{\theta}, \tilde{\phi} ) : \overline{\alpha} \to \overline{\beta}$, where 
  $$\tilde{\theta} : E( \Lambda \rtimes_\alpha \mathcal{G}) \to  E(\Pi \rtimes_\beta \mathcal{H}) $$ is given by $\lambda \delta _{\omega} \mapsto \theta (\lambda ) \delta _{\phi (\omega)},$ $(\omega \in {\mathcal G}^{(0)}, \lambda \in D_{\omega}),$ and $$ \tilde{\phi} : ( \Lambda \rtimes_\alpha \mathcal{G})/{\sigma} \to (\Pi \rtimes_\beta \mathcal{H})/{\sigma} $$ is determined by
  $\overline{\lambda \delta _g} \mapsto \overline {\theta(\lambda) \delta_{\phi(g)}},$ $(g\in \mathcal G , \lambda \in D_g). $ Then for any $\omega \in {\mathcal G}^{(0)}, \lambda \in D_{\omega}$ we have that $$\theta (\theta _{\alpha} (\lambda \delta _{\omega})) = \theta (\lambda)  = \theta_{\beta}(\theta(\lambda)\delta_{\phi(\omega)})$$ and  for every $g \in {\mathcal G}, \lambda \in D_{g}$ we see that
  $$\phi (\phi _{\alpha} (\overline{\lambda \delta _{g}})) = \phi (g) = \phi_{\beta}(\overline{\theta(\lambda)\delta_{\phi(g)}})= \phi_{\beta} (\tilde{\phi}(\overline{\lambda\delta_g})).$$ This shows that the following diagram commutes
      \[\begin{tikzcd}
     \overline{\alpha} \ar[r, "{(\theta_\alpha, \phi_\alpha)}"] \ar[d, "{(\tilde{\theta}, \tilde{\phi})}"']& \alpha \ar[d, "{(\theta, \phi)}"]\\ \overline{\beta} \ar[r, "{(\theta_\beta, \phi_\beta)}"] & \beta
    \end{tikzcd}\] proving the desired naturality.\end{proof}

%(\lambda\delta_g)^{-1} = $ \eqref{eq:inverseFormula}
%\cite{DSpactionscat}

\end{document}